\documentclass[11pt,reqno]{amsart}
\usepackage[T1]{fontenc}
\usepackage{newpxtext}
\usepackage{amsmath,amsthm,mathtools,newpxmath}
\usepackage{microtype,booktabs,placeins}
\usepackage[margin = 1in]{geometry}
\usepackage{xcolor,tikz}
\definecolor{lag}{HTML}{0E5068}
\definecolor{fluct}{HTML}{A4411F}
\definecolor{guide}{HTML}{CBD4D6}
\definecolor{axis}{HTML}{41494F}
\definecolor{ink}{HTML}{164C61}
\usepackage[colorlinks=true,linkcolor=blue,citecolor=red,urlcolor=black]{hyperref}

\newtheorem{theorem}{Theorem}

\theoremstyle{definition}
\newtheorem{definition}{Definition}
\newcommand{\R}{\mathbb R}
\newcommand{\T}{\mathbb T}
\newcommand{\ex}{e_x}
\newcommand{\UC}{U_{\rm C}}
\newcommand{\UP}{U_{\rm P}}
\newcommand{\Ul}{U_{\rm lam}}
\newcommand{\norm}[1]{\lVert #1\rVert}
\newcommand{\gturb}{\gamma_{\rm turb}}

\newcommand{\file}[1]{\text{\small\texttt{\detokenize{#1}}}}
\newcommand{\codetree}{https://github.com/zhuolunyang0629/turbulence-threshold-verification/tree/aeeecd691f80e5db8e31f4548dfd8a6251158b45}

\numberwithin{equation}{section}
\allowdisplaybreaks[1]
\title[On the turbulence threshold for Couette and Poiseuille flows]
{On the turbulence threshold for plane Couette flow\\
 and pipe Poiseuille flow}
\author[D. Bian]{Dongfen Bian\textsuperscript{1}}
\author[E. Grenier]{Emmanuel Grenier\textsuperscript{2}}
\author[G. Iooss]{G\'erard Iooss\textsuperscript{3}}
\author[Z. Yang]{Zhuolun Yang\textsuperscript{4}}
\date{}

\thanks{\textsuperscript{1}School of Mathematics and Statistics, Beijing Institute of Technology,
Beijing 100081, China. \href{mailto:biandongfen@bit.edu.cn}{\texttt{biandongfen@bit.edu.cn}}}
\thanks{\textsuperscript{2}Academy of Mathematics and Systems Science, Chinese Academy of Sciences,
Beijing, China. \href{mailto:emmanuelgrenier@amss.ac.cn}{\texttt{emmanuelgrenier@amss.ac.cn}}}
\thanks{\textsuperscript{3}Laboratoire J. A. Dieudonn\'e, I.U.F., Universit\'e C\^ote d'Azur,
Parc Valrose, 06108 Nice Cedex 02, France. \href{mailto:iooss.gerard@orange.fr}{\texttt{iooss.gerard@orange.fr}}}
\thanks{\textsuperscript{4}Department of Mathematics, The Ohio State University,
231 West 18th Avenue, Columbus, OH 43210, USA. \href{mailto:yang.8242@osu.edu}{\texttt{yang.8242@osu.edu}}}

\begin{document}

\begin{abstract}
We study how small a perturbation of plane Couette flow or pipe Poiseuille flow can be
without decaying as time tends to infinity.
For all sufficiently large Reynolds numbers~$R$, we construct three-dimensional steady
solutions at a relative~$L^2$ distance of order~$R^{-1/2}$ from plane Couette flow and
travelling waves at a distance of order~$R^{-1}$ from pipe Poiseuille flow.
In the pipe we consider both prescribed flux and prescribed pressure gradient.
We call~$\gturb$ the turbulence threshold from~$X$ to~$Y$ if every perturbation
with initial~$X$-norm sufficiently small compared with~$R^{-\gturb}$ decays in~$Y$,
while some perturbation with initial~$X$-norm comparable to~$R^{-\gturb}$ does not.
For $X=Y=L^2$, our results imply that the thresholds, if they exist, are at least~$1/2$
and~$1$, respectively.
The proof relies on a computer-assisted estimate of the inverse of the linearized
operator which is uniform in the distance to the wall in rescaled variables.
\end{abstract}
\maketitle

\section{Introduction}

In this article, we study the transition to turbulence for plane Couette flow and
Poiseuille flow in a circular pipe. More precisely, we consider the three-dimensional
incompressible Navier--Stokes equations
\begin{equation}\label{NS}
 \partial_t U+(U\cdot\nabla)U-\nu\Delta U+\nabla P=0,\qquad
 \nabla\cdot U=0 .
\end{equation}
Here~$U$ denotes the velocity of the fluid, $P$ the pressure and~$\nu=R^{-1}$ the
inverse Reynolds number. We denote by~$\Ul$ the laminar solution of~\eqref{NS} and
by~$u=U-\Ul$ a perturbation of~$\Ul$.

How small can an initial perturbation be and still induce transition to turbulence?
Let~$a(R)$ denote the minimum amplitude of such perturbations measured in the energy
norm. Trefethen et al.~\cite[p.~582]{TTRD} conjectured that for plane Couette
flow~$a(R)=O(R^\beta)$ for some~$\beta<-1$. More generally, Baggett and
Trefethen~\cite[p.~1043]{BT} proposed to determine the \emph{threshold exponent}
\begin{equation*}
 \alpha=\inf\big\{\beta\in\R\mid a(R)=O(R^\beta)
                      \text{ as }R\to+\infty\big\}.
\end{equation*}

The answer depends on what one means by transition. Bedrossian, Germain and
Masmoudi~\cite[Definition~1.4 and Question~(Q1)]{survey} formulated the following
\emph{stability threshold} problem. Given two norms~$X$ and~$Y$, find the
smallest~$\gamma>0$ such that
\begin{equation*}
 \norm{u(0)}_X\ll\nu^\gamma
 \quad\Longrightarrow\quad
 \sup_{t>0}\norm{u(t)}_Y\ll1
 \quad\text{and}\quad
 \lim_{t\to+\infty}\norm{u(t)}_Y=0\,.
\end{equation*}
Here and in the sequel, we write~$a\lesssim b$ if~$a\le Cb$ for some constant~$C$
independent of~$\nu$, and~$a\ll b$ if~$C$ is sufficiently small, as
in~\cite[Section~2.1.1]{BGM}. We write~$a\approx b$ if~$a\lesssim b$ and~$b\lesssim a$.

For~$\norm{u(0)}_X\gg\nu^\gamma$, Bedrossian, Germain and Masmoudi~\cite[p.~543]{BGM}
speak of \emph{possible} instability. In Question~(Q2) of~\cite[p.~378, (1.5)]{survey},
with~$\gamma$ optimal in~(Q1) and~$\gamma'<\gamma$, they ask for a classification of all
solutions satisfying
\begin{equation*}
 \nu^\gamma\lesssim\norm{u(0)}_X\lesssim\nu^{\gamma'}
 \qquad\text{and}\qquad
 \sup_{t\ge0}\norm{u(t)}_Y\gtrsim1\,.
\end{equation*}

Notice that such a perturbation may still converge to zero as~$t\to+\infty$. On the
other hand, the perturbations constructed in this paper remain small in~$L^2$ for all
time and do not decay. We are interested in the second conclusion in~(Q1), namely,
whether for fixed~$\nu>0$ the flow \emph{relaminarizes}, i.e., whether
$\norm{u(t)}_Y\to0$ as~$t\to+\infty$.

\section{The turbulence threshold}

We fix the domain, the boundary conditions, the driving law and a class of global
solutions of~\eqref{NS}. For two norms~$X$ and~$Y$ independent of~$\nu$, we propose the
following definition.

\begin{definition}\label{def:threshold}
We call the exponent~$\gturb=\gturb(X,Y)$ the \emph{turbulence threshold} from~$X$ to~$Y$ if, for all sufficiently small~$\nu>0$, every solution satisfies
\begin{equation*}
 \norm{u(0)}_X\ll\nu^{\gturb}
 \quad\Longrightarrow\quad
 \lim_{t\to+\infty}\norm{u(t)}_Y=0\,,
\end{equation*}
and for each~$\gamma'\le\gturb$ there exists a solution satisfying
\begin{equation*}
 \nu^{\gturb}\lesssim\norm{u(0)}_X\lesssim\nu^{\gamma'}
 \qquad\text{and}\qquad
 \limsup_{t\to+\infty}\norm{u(t)}_Y>0\,.
\end{equation*}
\end{definition}

Notice that we allow~$\gamma'=\gturb$. Thus for the second condition it suffices to
find, for each sufficiently small~$\nu$, one solution
with~$\norm{u(0)}_X\approx\nu^{\gturb}$ which does not converge to~$\Ul$ in~$Y$. The
positive upper limit in the definition may tend to zero as~$\nu\to0$.

It follows that, whenever it exists, $\gturb$ is the smallest exponent~$\gamma$ for
which~$\norm{u(0)}_X\ll\nu^\gamma$ implies decay in~$Y$. Indeed, if~$\gamma<\gturb$, the
second condition of the definition gives a nondecaying perturbation
with~$\norm{u(0)}_X\approx\nu^{\gturb}\ll\nu^\gamma$ for~$\nu$ sufficiently small. In
particular, when both exponents exist, $\gturb$ is at most the stability threshold
in~(Q1) for the same norms and the same class of solutions.

For a steady or time-periodic solution with~$u(0)\ne0$, we have~$u(t)=u(0)$ for
arbitrarily large~$t$. Thus the first condition in Definition~\ref{def:threshold}
implies~$\nu^{\gturb}\lesssim\norm{u(0)}_X$. We are therefore led to look for such
solutions as close as possible to the laminar flow.

In what follows we consider all Leray--Hopf solutions
with~$\norm{u(0)}_X<\infty$. For prescribed flux the Leray--Hopf formulation uses
divergence-free test functions of zero flux. Unless otherwise specified, we take
\begin{equation}\label{amplitude}
 \norm u_X=\norm u_Y=\frac{\norm u_2}{\norm{\Ul}_2}\,,
\end{equation}
where the $L^2$ norms are taken over the whole periodic domain, without subtracting the mean.

\section{Main results}\label{results}

Let~$\T_L=\R/L\mathbb Z$. For a velocity profile~$U_R$ we denote by~$A_R$ its relative
distance to the laminar flow and by~$B_R$ the corresponding squared relative distance of
the gradients, i.e.,
\begin{equation}\label{AB}
 A_R=\frac{\norm{U_R-\Ul}_2}{\norm{\Ul}_2},\qquad
 B_R=\frac{\norm{\nabla(U_R-\Ul)}_2^2}{\norm{\nabla\Ul}_2^2}.
\end{equation}

We first consider plane Couette flow. The two plates~$y=\pm1$ move with
velocities~$\pm\ex$, where~$\ex$ denotes the unit vector in the~$x$ direction. We impose
periodic boundary conditions in~$x$ and~$z$ on the velocity and pressure. In this case
the laminar solution is~$\UC=y\ex$. Our first main result is the following.

\begin{theorem}[Plane Couette flow]\label{Couette}
For every $L_x,L_z>0$ and every sufficiently large $R$,
\eqref{NS} has a smooth steady solution $(U_R,P_R)$ in
$\T_{L_x}\times(-1,1)\times\T_{L_z}$ with $U_R|_{y=\pm1}=\pm\ex$,
$\partial_x U_R\not\equiv0$ and $\partial_z U_R\not\equiv0$.
For this solution, with $\Ul=\UC$,
\begin{equation}\label{estC}
 6.65<\sqrt R\,A_R<6.66,\qquad
 6.65<\sqrt R\,B_R<6.66 .
\end{equation}
\end{theorem}

We remark that the prescribed periods need not be the least periods of the solution. The
part of the velocity depending on~$x$ is concentrated near~$y=0$ on the
scale~$\sqrt{\nu}$. However, the change in the mean streamwise velocity extends over the
whole channel and gives the leading contribution to~$A_R$. The change in the stress on the
plates determines~$B_R$. Indeed, since~$U_R-\UC$ vanishes on both
plates, integrating~$\partial_y(U_R-\UC)_1$ we have
\begin{equation*}
 \int\nabla\UC:\nabla(U_R-\UC)=0,\qquad
 B_R=\frac{\norm{\nabla U_R}_2^2}{\norm{\nabla\UC}_2^2}-1\,.
\end{equation*}

We next consider Poiseuille flow in a circular pipe of radius one and axial period~$L$.
Let~$(x,r,\theta)$ denote the cylindrical coordinates. We impose the no-slip boundary
condition at~$r=1$. The laminar solution~$\UP=(1-r^2)\ex$ has flux~$\pi/2$ and pressure
drop per unit length~$4/R$. We prescribe either the flux or the pressure gradient,
allowing the other quantity to depend on time.

\begin{theorem}[Pipe Poiseuille flow]\label{Poiseuille}
For every $L>0$ and every sufficiently large $R$, \eqref{NS} has
smooth travelling waves
\[
 U=U_R(x-c_Rt,r,\theta),\qquad
 P=-G_R x+p_R(x-c_Rt,r,\theta)
\]
in $\T_L\times\{x_\perp\in\R^2:|x_\perp|<1\}$. Here $U_R|_{r=1}=0$,
and $U_R$ and $p_R$ are periodic in their first variable.
The profiles depend on both $x$
and $\theta$ and are invariant under rotation through $2\pi/11$.
The period $L$ may contain several identical cells.

With $\Ul=\UP$ and $Q_R$ denoting the flux, the two families satisfy
\[
 \begin{array}{lll}
 \text{fixed flux} & Q_R=\pi/2, & B_R=R G_R/4-1,\\[2pt]
 \text{fixed pressure gradient} & G_R=4/R, & B_R=1-2Q_R/\pi .
 \end{array}
\]
For both families, with the same constants independent of $L$,
\begin{equation}\label{estP}
 R A_R\longrightarrow A_\infty,\qquad
 R^{4/3}B_R\longrightarrow B_\infty,\qquad
 R^{2/3}(1-c_R)\longrightarrow\lambda_\infty ,
\end{equation}
where
\[
 \begin{aligned}
 2704.230395418&< A_\infty <2704.230395419,\\
 62882.2434107&< B_\infty <62882.2434108,\\
 368.716079561&< \lambda_\infty <368.716079562 .
 \end{aligned}
\]
Finally, for $j=0,1$,
\[
 \lim_{D\to\infty}\limsup_{R\to\infty}
 \frac{\displaystyle\int_{r>D R^{-1/3}}
            |\nabla^j(U_R-\UP)|^2}
      {\displaystyle\int_{r<1}|\nabla^j(U_R-\UP)|^2}=0 .
\]
\end{theorem}

In this case the perturbation is of order~$\nu^{2/3}$ near the axis on the
scale~$r\sim\nu^{1/3}$. Since the area of this part of the cross-section is of
order~$\nu^{2/3}$, we gain another factor~$\nu^{1/3}$ in the~$L^2$ norm, which explains
the order~$\nu$ in~\eqref{estP}.

\section{Discussion}

\subsection{Consequences for the turbulence threshold}
For the norms in~\eqref{amplitude}, denote by~$\gamma_{\rm C}$ and~$\gamma_{\rm P}$
the turbulence thresholds for plane Couette flow and pipe Poiseuille flow, respectively,
whenever they exist. For the solutions of Theorem~\ref{Couette} the velocity is
independent of time, while for those of Theorem~\ref{Poiseuille} it changes only by a
translation in~$x$. Thus in both cases~$\norm{u(t)}_Y=\norm{u(0)}_X=A_R>0$ for all~$t$.
It follows from Definition~\ref{def:threshold}, \eqref{estC} and~\eqref{estP} that
\begin{equation*}
 \nu^{\gamma_{\rm C}}\lesssim A_R\approx\sqrt{\nu}\quad\text{in the channel},\qquad
 \nu^{\gamma_{\rm P}}\lesssim A_R\approx\nu\quad\text{in the pipe}\,.
\end{equation*}
The latter estimate holds for both prescribed flux and prescribed pressure gradient.
Letting~$\nu\to0$, we obtain
\begin{equation}\label{gammas}
 \gamma_{\rm C}\ge\tfrac12,\qquad \gamma_{\rm P}\ge1 .
\end{equation}

It is an open question whether the two inequalities in~\eqref{gammas} are optimal.
The solutions constructed above already satisfy the second condition in
Definition~\ref{def:threshold} with exponents~$1/2$ and~$1$, respectively. Thus to
prove equality it suffices to show that there exist
constants~$c_{\rm C},c_{\rm P}>0$ such that for all sufficiently small~$\nu$ every
solution relaminarizes provided that
\begin{equation*}
 \norm{u(0)}_X\le c_{\rm C}\sqrt{\nu}\quad\text{in the channel},\qquad
 \norm{u(0)}_X\le c_{\rm P}\nu\quad\text{in the pipe}\,.
\end{equation*}
For plane Couette flow, Chen, Wei and Zhang~\cite[Theorem~1.1]{CWZ} proved decay for
initial perturbations of size at most~$c\nu$ in~$H^2$. We emphasize that the choice of
the norm is important here, since the periods of the elementary cells in our
construction tend to zero as~$\nu\to0$. For Poiseuille flow in a pipe, the spectral
estimate in~\cite[Theorem~1.1]{pipe} by the same authors concerns the linearized equations.

We may also take~$\norm{v}_X=\norm{\nabla v}_2/\norm{\nabla\Ul}_2$ for admissible~$H^1$
perturbations with zero trace on the walls, keeping~$Y$ as in~\eqref{amplitude}. In this
case~$\norm{u(0)}_X=\sqrt{B_R}$ for the solutions in Theorems~\ref{Couette}
and~\ref{Poiseuille}. Thus by~\eqref{estC} and~\eqref{estP}, the turbulence thresholds,
if they exist, are at least~$1/4$ and~$2/3$, respectively.

\subsection{Transition to turbulence in shear flows}\label{nagata}
Let us recall the stability diagram of Schmid and
Henningson~\cite[pp.~3--7, Fig.~1.2]{SH}. For~$R<R_E$ the energy of any perturbation
decreases monotonically. For~$R_E<R<R_G$ the energy of a perturbation may increase for
some time, although every solution eventually returns to the laminar flow. Notice that
the existence of a second steady solution, even if it is unstable, precludes global
stability of the laminar flow. Thus the critical Reynolds number~$R_G$ for global
stability may be smaller than the Reynolds number~$R_T$ for the onset of sustained turbulence.

For~$R>R_G$ the laminar flow may still be \emph{conditionally stable}, i.e., all
sufficiently small perturbations decay. There are also arbitrarily large perturbations
which decay.
For example, for plane Couette flow, $u=b e^{-\nu\pi^2t}\sin(\pi y)\ex$ is such a
perturbation for any~$b\in\R$.

Estimates of the amplitude below which all disturbances decay were obtained by Kreiss,
Lundbladh and Henningson~\cite[Section~2]{KLH} and Liefvendahl and
Kreiss~\cite[p.~311]{LK}. Chapman~\cite{Ch} studied the dependence of the size of
the basin of attraction of the laminar flow on~$R$.

If we measure the initial perturbation in~$X$ and take failure to relaminarize in~$Y$
as the criterion for transition, then Definition~\ref{def:threshold} implies
$\alpha=-\gturb$ in the notation of Baggett and Trefethen~\cite{BT}, provided
$\gturb$ exists. However, $\alpha$ may exist even when~$\gturb$ does not. For instance, if
$a(R)\approx R^{-\gamma}\log R$, then~$\alpha=-\gamma$, although no exponent
satisfies both conditions in Definition~\ref{def:threshold}.

It is interesting to compare~\eqref{estP} with the experiment of Hof, Juel and
Mullin~\cite{HJM}. They injected a pulse of water through six holes in the wall of a
pipe and found that the minimum injection rate needed to trigger turbulence downstream,
divided by the flux in the pipe, was of order~$R^{-1}$. Although the same power appears
in~\eqref{estP}, the quantity measured in the experiment is a ratio of fluxes,
whereas~$A_R$ is the relative~$L^2$ norm of a velocity perturbation. The agreement of
the two powers alone does not imply that~$\gamma_{\rm P}=1$.

\subsection{The lift-up effect and the self-sustaining process}

We illustrate by an example for plane Couette flow the distinction between transient
growth and failure to relaminarize. Recall that for a smooth
perturbation~$u=(u_1,u_2,u_3)$ of~$\UC$, the Reynolds--Orr
equation~\cite[Eq.~(1.11)]{SH} reads
\begin{equation*}
 \frac12\frac{d}{dt}\norm{u}_2^2
 =-\int u_1u_2\,dx\,dy\,dz-\nu\norm{\nabla u}_2^2\,.
\end{equation*}
Consider a pair of counter-rotating streamwise vortices, usually called \emph{rolls}.
Where the rolls lift slower fluid into a faster layer, we have~$u_2>0$ and~$u_1<0$, and
where they carry faster fluid downwards, we have~$u_2<0$ and~$u_1>0$. In both cases the
first term on the right hand side gives a positive contribution to the energy of the
perturbation. The resulting regions of low and high streamwise velocity are called \emph{streaks}.

To see this \emph{lift-up effect}~\cite[Sections~1.3 and~1.4.2]{BGM} directly
from~\eqref{NS}, let us consider solutions independent of~$x$. We set~$\tau=\nu t$ and write
\[
 u=(v_1,\nu v_2,\nu v_3)(\tau,y,z),\qquad
 P=\nu^2 q(\tau,y,z),\qquad v_\perp=(v_2,v_3).
\]
Substituting in~\eqref{NS}, we obtain
\[
 \begin{aligned}
  \partial_\tau v_\perp+(v_\perp\cdot\nabla)v_\perp
    -\Delta v_\perp+\nabla q&=0,\qquad \nabla\cdot v_\perp=0,\\
  \partial_\tau v_1+v_\perp\cdot\nabla v_1-\Delta v_1&=-v_2,
 \end{aligned}
\]
where~$\nabla$ and~$\Delta$ are taken in the variables~$(y,z)$ and~$v_1,v_\perp$ vanish at~$y=\pm1$.

We take~$v_1(0)=0$ and fix smooth divergence-free initial data~$v_\perp(0)$ vanishing on
the plates with~$v_2(0)\not\equiv0$. Then~$\partial_\tau v_1(0)=-v_2(0)\not\equiv0$.
Since the above system is independent of~$\nu$, we can choose~$\tau_0>0$ independent
of~$\nu$ such that
\[
 \norm{u(0)}_X\approx\nu,\qquad \norm{u(\tau_0/\nu)}_Y\gtrsim1.
\]
On the other hand, by the energy estimate and the Poincar\'e inequality, $v_\perp$
decays exponentially in~$L^2$. Applying the same estimates to the equation for~$v_1$
with the exponentially decaying right hand side~$-v_2$, we obtain exponential decay
of~$v_1$ as well. Thus a perturbation of order~$\nu$ grows to order one and eventually
decays to zero. For the solutions of Theorems~\ref{Couette} and~\ref{Poiseuille}, we
have~$\norm{u(t)}_Y=A_R>0$ for all~$t$ and~$A_R\to0$ as~$R\to+\infty$.

In the above example the equations for the rolls are independent of the streaks. For
solutions depending on~$x$, the streaks can in turn sustain the rolls. In the
\emph{self-sustaining process} proposed by Waleffe~\cite[Section~II, Fig.~1]{W97}, the
streaks produced by the rolls become unstable to a wave depending on~$x$ which bends the
streaks in the spanwise direction. The wave extracts energy from the streaks and,
although its average in~$x$ is zero, its Reynolds stresses can regenerate the rolls.

\subsection{Three-dimensional equilibria of plane Couette flow}\label{sec:equilibria}
By continuation of a branch of equilibria bifurcating from Taylor vortices,
Nagata~\cite[Sections~2 and~3]{N} obtained numerically three-dimensional equilibria at
zero rotation. Waleffe~\cite[Sections~IV and~V]{W03} recovered these equilibria by
continuation from free-slip to no-slip boundary conditions. Equilibria concentrated near
the centre of the channel, as in Theorem~\ref{Couette}, were computed by Eckhardt and
Zammert~\mbox{\cite[Section~3.1]{EZ}}. We do not know whether the solutions constructed
in this paper belong to Nagata's branch.

For the equilibria in Theorem~\ref{Couette} we can determine the directions of the
energy transfers in Waleffe's self-sustaining process. To this end we write
\begin{equation}\label{c:decomp}
 U_R=M(y)\ex+s(y,z)\ex+\mathbf r(y,z)+\mathbf w(x,y,z)\,,
\end{equation}
where~$M$ is the horizontal average of~$(U_R)_1$ and~$M+s$ is its average in~$x$.
Here~$s$ denotes the streak, $\mathbf r$ the rolls, i.e., the transverse part of the
average of~$U_R$ in~$x$, and~$\mathbf w=(w_1,w_2,w_3)$ the wave, with zero average
in~$x$. Denote by~$[\,\cdot\,]$ the volume average. Taking the inner product
of~\eqref{NS} with~$\mathbf r$ and integrating by parts, we have
\begin{equation}\label{c:roll-work}
 \nu\big[|\nabla\mathbf r|^2\big]
 =-\big[\mathbf r\cdot(\mathbf w\cdot\nabla)\mathbf w\big]
 =\big[\mathbf w\cdot(\mathbf w\cdot\nabla)\mathbf r\big]\,.
\end{equation}
In particular, the work done by the Reynolds stresses of the wave on the rolls is equal
to the viscous dissipation of the rolls. For the solutions in Theorem~\ref{Couette}, the
work done on the wave by the mean shear and by the streak satisfies, respectively,
\[
 -[M'w_1w_2]<0,\qquad
 -[w_1\,\mathbf w\cdot\nabla s]>
 \nu\big[|\nabla\mathbf w|^2+|\nabla\mathbf r|^2\big].
\]
Thus the wave returns energy to the mean flow. The energy transferred from the streak to
the wave compensates for this loss as well as for the viscous dissipation of both the
wave and the rolls. All these transfers take place simultaneously in a steady flow.

\subsection{The basin of attraction of plane Couette flow}
Pringle, Willis and Kerswell~\cite[Section~1]{PWK} looked for a perturbation of least
energy on the laminar--turbulent boundary, called a \emph{minimal seed}. For plane
Couette flow, the dependence of this energy on~$R$ was studied by Duguet et
al.~\cite[p.~084103-2]{DMBH}.

At~$R=1000$, Wang, Gibson and Waleffe~\cite[Fig.~5]{WGW} followed numerically the two
branches of the unstable manifold of a lower branch equilibrium. One of the trajectories
returned to the laminar flow while the other developed turbulent motion. We remark that
upon enlarging the domain one may encounter instabilities with longer periods. In the
case of Theorem~\ref{Couette}, although the channel is fixed, the number of elementary
cells in the channel tends to infinity with~$R$.

It would be interesting to know whether, for all sufficiently small~$\nu$, there exist
solutions with~$\norm{u(0)}_X=o(\sqrt{\nu})$ converging in~$L^2$, possibly up to
translations, to the equilibria of Theorem~\ref{Couette}. Since translations preserve
the distance to~$\UC$, we would have~$\lim_{t\to+\infty}\norm{u(t)}_Y=A_R>0$.
By Definition~\ref{def:threshold} this would imply~$\gamma_{\rm C}>1/2$ whenever
the threshold exists.

\medskip

\subsection*{AI disclosure}
We obtained Theorem \ref{Couette} accidentally with ChatGPT Astra 6.3 while working on other objectives. We went on searching for Theorem \ref{Poiseuille}. We found the results interesting, so we polished the writing and proposed Definition \ref{def:threshold}. We claim no credit for the proof of Theorems \ref{Couette} and \ref{Poiseuille}.
The computer generated proofs can be found on Hexagon.
The programs and numerical data for Theorems~\ref{Couette} and~\ref{Poiseuille}
are available in our
\href{https://github.com/zhuolunyang0629/turbulence-threshold-verification}{GitHub repository}
(revision~\href{\codetree}{\file{aeeecd691f80}}).

\end{document}